\documentclass{amsart}

\usepackage{amsmath, amssymb, amsthm, marginnote, ltxcmds, adjustbox, stmaryrd, graphicx, bbold, extarrows}
\usepackage{esvect}

\usepackage{mathtools, stackengine, changepage, ragged2e}

\usepackage{todonotes}

\usepackage{mathrsfs}

\definecolor{cite}{HTML}{11871E}
\definecolor{url}{HTML}{698996}
\definecolor{link}{HTML}{912F1B}

\usepackage[pdfencoding=unicode, colorlinks=true, linkcolor=link, citecolor=cite, urlcolor=url, linktocpage]{hyperref}

\usepackage[backend=biber, style=alphabetic, maxnames=10, maxalphanames=3, minalphanames=3]{biblatex}
\usepackage{tikz}
\usetikzlibrary{cd}
\usetikzlibrary{arrows, arrows.meta, positioning, calc}
\tikzcdset{arrow style=tikz, diagrams={>={Straight Barb[scale=0.8]}}}

\tikzstyle{arrow} = [-{Straight Barb[scale=0.8]}, line width=0.2mm]
\tikzset{
	math to/.tip={Glyph[glyph math command=rightarrow]},
	loop/.tip={Glyph[glyph math command=looparrowleft, swap]},
}

\usepackage{enumitem}
	{\end{enumerate}%
}

\usepackage[
letterpaper,
twoside=false,
textheight=22cm,
textwidth=14.4cm,
marginparsep=0.75cm,
marginparwidth=2.5cm,
heightrounded,
centering
]{geometry}

\usepackage{lineno}

\usepackage{contour}

\contourlength{0.5pt}

\usepackage{libertine}
\usepackage{stmaryrd}

\usepackage[capitalise]{cleveref}

\Crefname{prop}{Proposition}{Propositions}
\Crefname{lem}{Lemma}{Lemmas}
\Crefname{cor}{Corollary}{Corollaries}
\Crefname{thm}{Theorem}{Theorems}
\Crefname{alphThm}{Theorem}{Theorems}

\Crefname{defn}{Definition}{Definitions}
\Crefname{rmk}{Remark}{Remarks}

\Crefname{question}{Question}{Questions}
\Crefname{example}{Example}{Examples}

\Crefname{figure}{Figure}{Figures}

\crefformat{equation}{(#2#1#3)}
\crefformat{section}{\S#2#1#3}
\crefmultiformat{section}{\S\S#2#1#3}{and~#2#1#3}{, #2#1#3}{, and~#2#1#3}

\newtheorem{thm}{Theorem}[section]

\newtheorem{lem}[thm]{Lemma}
\newtheorem{cor}[thm]{Corollary}

\theoremstyle{definition}
\newtheorem*{defn*}{Definition}
\newtheorem{defn}[thm]{Definition}

\theoremstyle{remark}
\newtheorem{rmk}[thm]{Remark}
\newtheorem{obs}[thm]{Observation}

\newcommand{\family}{\mathcal{F}}

\newcommand{\calg}{\mathrm{CAlg}}
\newcommand{\spc}{\mathcal{S}}

\newcommand{\ind}{\mathrm{Ind}}
\newcommand{\res}{\mathrm{Res}}

\newcommand{\presentable}{\mathrm{Pr}}

\newcommand{\orbit}{\mathcal{O}}
\newcommand{\spectra}{\mathrm{Sp}}
\newcommand{\finite}{\mathrm{Fin}}

\newcommand{\stable}{\mathrm{st}}

\DeclareMathOperator{\map}{\mathrm{Map}}
\DeclareMathOperator{\fib}{\operatorname{fib}}
\DeclareMathOperator{\cofib}{\operatorname{cofib}}
\DeclareMathOperator{\func}{\mathrm{Fun}}

\newcommand{\unit}{\mathbb{1}}

\newcommand{\proper}{\mathcal{P}}

\newcommand{\arrdisp}{0.33ex}
\newcommand{\arrdisplacementsp}{0.72ex}

\newcommand{\ardis}{\ar@<\arrdisp>}
\newcommand{\ardissp}{\ar@<\arrdisplacementsp>}

\newcommand{\sph}{\mathrm{\sph}}

\newcommand{\cA}{\mathcal{A}}
\newcommand{\cI}{\mathcal{I}}

\newcommand{\cC}{\mathcal{C}}

\newcommand{\Loc}[2]{\mathrm{Loc}_{#1}(#2)}

\newcommand*\cocolon{%
	\nobreak
	\mskip6mu plus1mu
	\mathpunct{}%
	\nonscript
	\mkern-\thinmuskip
	{:}%
	\mskip2mu
	\relax
}



\title{Characterisation of equivariant Poincar\'e duality spaces}
\author{ \large\textsc{Christian} KREMER}

\date{\today}

\begin{document}
	\maketitle

	\begin{abstract}
		We give a characterisation of $G$-equivariant Poincar\'e spaces, where $G$ is a finite group. To demonstrate its applicability, we use it to show that for a certain class of $G$-spaces - compact Borel spaces with aspherical underlying space - being $G$-Poincar\'e is equivalent to various fixed point spaces being nonequivariant Poincar\'e duality spaces in Wall's original sense.
	\end{abstract}
	
	\section{Introduction}
	
	Equivariant Poincar\'e duality, as developed jointly with Hilman and Kirstein \cite{pd1, pd2}, is an equivariant analog of classical Poincar\'e duality. It is a property, not structure, for a compact $G$-space ($G$ a finite group) to satisfy equivariant Poincar\'e duality, and those compact $G$-spaces that satisfy it are called \textit{$G$-Poincar\'e spaces}. Examples of such are the $G$-homotopy types of smooth closed $G$-manifolds. This notion generalises Wall's Poincar\'e duality spaces \cite{W67} to the presence of a group action. Equivariant Poincar\'e duality can both be used to \textit{obstruct} the existence of certain group actions on manifolds, see \cite[Sec. 5]{pd1}, and to \textit{construct} group actions on manifolds using equivariant versions of surgery theory. See \cite{kremer2026} for a particular instance of applications to the Nielsen realisation problem.
	
	This article gives a characterisation of equivariant Poincar\'e duality spaces, purely in terms of an algebraic condition. To introduce it, if $X$ is a $G$-space, write $\epsilon \colon X^G \rightarrow X$ for the inclusion of its $G$-fixed points.
	
		\begin{thm}
		\label{thm:characterisation_of_pd}
		Let $X$ be a compact $G$-space. Assume that
		\begin{enumerate}
			\item for each $H < G$, the $H$-space $\res_H^G$ is $H$-Poincar\'e;
			\item the space $X^G$ is a (non-equivariant) Poincar\'e space.
		\end{enumerate}
		Then $X$ is $G$-Poincar\'e if and only if the cofibre
		\begin{equation}
			\label{eq:cofibre}
			\cofib(X^G_\ast \rightarrow X^G_\ast \epsilon^\ast \epsilon_!) \in \func(\Loc{G}{X^G}, \spectra_G)
		\end{equation}
		sends compact objects to $\proper$-nilpotent $G$-spectra.
	\end{thm}
	
	For the precise notations in the above theorem, see \cref{subsec:recollection_on_equiv_pd}. By applying this theorem inductively, note that it gives a method to check wether a given compact $G$-space is a $G$-Poincar\'e space. The assumption on \cref{eq:cofibre} is not always justified, see \cite[Cor. 5.1.16.]{pd1} for a counterexample.

	To illustrate that \cref{thm:characterisation_of_pd} is useful in practice, we use it in a concrete example which occurs in the Nielsen realisation problem. Recall that a $G$-space $X$ is \textit{Borel} if for each $H \leq G$ the canonical map $X^H \rightarrow X^{hH}$ is an equivalence. Examples of compact Borel $G$-spaces are closed Riemannian manifolds of nonpositive curvature with isometric $G$-action, see \cite{kremer2025}. 
	
	\begin{thm}
		\label{thm:borel_aspherical_pd}
		Assume that $X$ is a compact and Borel $G$-space, and assume that its underlying space $X^{e}$ is aspherical, i.e. conncted with vanishing higher homotopy groups. Then the following are equivalent.
		\begin{enumerate}
			\item The $G$-space $X$ is $G$-Poincar\'e.
			\item For each $H \leq G$, the space $X^H$ is a non-equivariant Poincar\'e space.
		\end{enumerate}
	\end{thm}
	
	The special cases of \cref{thm:characterisation_of_pd,thm:borel_aspherical_pd} for $G=C_p$ were proved in \cite{pd2}. This article gives a generalisation, and in the case of \cref{thm:characterisation_of_pd} also a simplification of the proof. 

	The main relevance of \cref{thm:borel_aspherical_pd} to the author is that it is useful in the Nielsen realisation problem. The proof of the main result of \cite{kremer2026} uses \cref{thm:borel_aspherical_pd} in the aforementioned known case $G=C_p$. The above result helps to generalise that result, showing that \cref{thm:borel_aspherical_pd} has direct geometric applications. 
	Instead of aiming for the greatest generality, we give a sample corollary.
	
	\begin{cor}
		Let $M^d$ be an oriented aspherical manifold of dimension at least six with word-hyperbolic fundamental group. Let $G$ be a periodic finite group of odd order, and $\alpha \colon G \rightarrow \mathrm{Out}(\pi_1(M)) \simeq \mathrm{hAut}(M)$ a group homomorphism. 
		Assume that
		\begin{enumerate}
			\item For each $e \neq H \subset G$, the map $M^{hG} \rightarrow M^{hH}$ is an equivalence.
			\item The space $M^{hG}$ is homotopy equivalent to some PL-manifold of dimension at most $(d-2)/2$.
		\end{enumerate}
		Then $\alpha$ refines to a Borel $G$-action on $M$ by homeomorphisms.
	\end{cor}
	
	\begin{proof}
		We use \cite[Thm. 6.2.1.]{kremer2026}. The only non-obvious condition to check is condition $(4)$. Let $X$ be a the Borel $G$-space associated to $(M,\alpha)$ which has $X^H = M^{hH} $. We may use \cite[Cor. 1.6.]{semifree} to produce a semifree isovariant structure on $X$. To show that it is finite, we note that the same argument as \cite[Thm. 2.3.1.]{kremer2026} implies that that isovariant structure can be chosen to be finite.
	\end{proof}
	
	\begin{rmk}
		\cref{thm:borel_aspherical_pd} also has relevance to the work of Heuts--Patchkoria \cite{HP26}. They introduce, for a discrete group $\Gamma$ with a finite model for the universal space $E_\finite \Gamma$ for the family of finite subgroups a dualising spectrum $D_\Gamma$. If $\Gamma$ has a torsionfree normal subgroup $\pi \subset \Gamma$ of finite index, let $X = \pi \backslash E_\finite \Gamma$, viewed as a $G \coloneqq \Gamma/\pi$-space with the residual $G$-action. The dualising system $D_\Gamma$ may be identified with $D_X \in \Loc{G}{X}$ in that case \cite[Prop. B.4.]{HP26}. Note that $X$ is a Borel $G$-space \cite[Thm. 1.3.]{kremer2025}. 
		
		In \cref{rmk:explicit_formulas_for_homotopy_fixed_points}, we explicitly give a criterion for $X$ to be $G$-Poincar\'e, purely in terms of the groups $\pi \subset \Gamma$. Namely, $X$ is a $G$-Poincar\'e space if and only if it is compact, and for each finite subgroup $F \subset \Gamma$, the subgroup $N_\pi F$ of elements of $\pi$ which normalise $F$ in $\Gamma$, is a Poincar\'e duality group.
		For the trivial subgroup, this specialises to $X^{e} \simeq B\pi$ being a Poincar\'e duality space.
	\end{rmk}
	
	\section{Equivariant Poincar\'e duality, recursively}
	
	In this section, we recollect some basics on equivariant Poincar\'e duality, some basics on nilpotence, and prove our characterisation theorem of equivariant Poincar\'e duality spaces.
	
	\subsection{Equivariant Poincar\'e duality}
	
	\label{subsec:recollection_on_equiv_pd}
	
	Let $G$ be a finite group and $X$ a $G$-space. Recall that there is a presentably symmetric monoidal stable category $\Loc{G}{X}$ of equivariant local systems on $X$. If $X = G/H$ is an orbit, then $\Loc{G}{G/H} \simeq \spectra_H$. For a map $f \colon X \rightarrow Y$ of $G$-spaces, there is are associated adjunctions
	\begin{equation*}
		\begin{tikzcd}
			\Loc{G}{X} \ar[r, bend left, "f_!"] \ar[r, bend right, "f_\ast"] & \Loc{G}{Y} \ar[l, "f^\ast"']
		\end{tikzcd}
	\end{equation*}
	and the adjunction $f_! \dashv f^\ast$ satisfies the projection formula. If the map $r\colon X \rightarrow \ast$ is considered, we write $X_!, X^\ast, X_\ast$ instead of $r_!, r^\ast, r_\ast$. Let $X$ be a compact $G$-space, and consider the maps $\Delta \colon X \rightarrow X \times X$  and $p \colon X \times X \rightarrow X$, projecting onto the first coordinate. Then the local system $D_X \coloneqq p_\ast \Delta_!(\unit) \in \Loc{G}{X}$ satisfies the \textit{twisted ambidexterity formula}
	\begin{equation*}
		X_\ast( -) \simeq X_!(- \otimes D_X) \in \func^L(\Loc{G}{X}, \spectra_G).
	\end{equation*}
	We recommend Cnossen's article \cite{Cnossen26} for a systematic treatment of twisted ambidexterity in terms of parametrised homotopy theory. In particular, if $f$ has compact fibres, then $f^\ast \dashv f_\ast$ satisfies the ``right projection formula"
	\begin{equation*}
		\label{eq:right_projection}
		f_\ast(-) \otimes (-) \xrightarrow{\simeq} f_\ast(- \otimes f^\ast(-))
	\end{equation*}
	as explained in \cite[Rem. 3.9.]{Cnossen26}. In the special setting of $G$-spaces, \cite{pd1} gives the following two useful results.
	\begin{itemize}
		\item If $X$ is a compact $G$-space, then the projection $q \colon G/H \times X \rightarrow X$ satisfies that
		\begin{equation*}
			\Loc{G}{X} \xrightarrow{q^\ast} \Loc{G}{G/H \times X} \simeq \Loc{H}{\res_H^G X}
		\end{equation*}
		sends $D_X$ to $D_{\res_H^G X}$.
		\item Writing $\epsilon \colon X^{G} \rightarrow X$ for the inclusion of $X^{G}$, considered as a $G$-space with trivial action, the composite
		\begin{equation*}
			\Loc{G}{X} \xrightarrow{\epsilon^\ast} \Loc{G}{X^G} \simeq \func(X^{G},\spectra_G) \xrightarrow{\Phi^G} \func(X^G,\spectra) \simeq \Loc{e}{X^{G}}
		\end{equation*}
		sends $D_X$ to $D_{X^G}$, now considered as a plain space. The functor $\Phi^G \colon \spectra_G \rightarrow \spectra$ is the \textit{geometric fixed point functor}, a symmetric monoidal colimits preserving functor.
	\end{itemize}
	In \cite{pd1}, a compact $G$-space $X$ is defined to be a \textit{$G$-Poincar\'e space} if the local system $D_X \in \Loc{G}{X}$ is invertible. For $G = e$ the trivial group, this genertalises the classical notion of Poincar\'e duality spaces introduced by Wall. The two bulletpoints above jointly prove the statment that if $X$ is a $G$-Poincar\'e space our sense, then $X^H$ is a Poincar\'e space in Wall's sense, for each $H \leq G$.

	\subsection{Nilpotence}
	
	\label{subsec:recollection_on_nilpotence}
	
	Let $\cC \in \calg(\presentable^L_\stable)$ be a presentably symmetric monoidal category. If $\cA$ is an $E_1$-algebra in $\cC$, then $\cI = \fib(\unit \rightarrow \cA)$ acquires the structure of a nonunital algebra in $\cC$. In particular, the multiplication maps induce a tower
	\begin{equation*}
		T_\bullet(\unit;\cA) \coloneqq ( \dots \cI^{\otimes 3} \rightarrow \cI^{\otimes 2} \rightarrow \cI \rightarrow \unit)
	\end{equation*}
	with $T_n(\unit;\cA) \coloneqq \cI^{\otimes n}$. If $c \in \cC$, the Adams tower of $c$ is simply defined by $T_\bullet(c;\cA) \coloneqq c \otimes T_\bullet(\unit; \cA)$. An object $c$ is called \textit{$\cA$-nilpotent} if there is an $n>0$ so that $T_n(c;\cA) \rightarrow c$ is the zero map. 
	
	From \cite{MNN17}, we recall the following notion of nilpotence in stable equivariant homotopy theory.
	\begin{defn}
		\label{def:family_nilpotence}
		Let $G$ b a finite group. A \textit{family of subgroups $\family$} is an upwards-closed subcategory of the orbit category $\orbit(G)$. If $\family$ is a family, consider the algebra $\cA_\family \coloneqq \prod_{G/H \in \family} (G/H)_+^\vee \in \spectra_G$. A $G$-spectrum $E$ is \textit{$\family$-nilpotent} if it is $\cA_\family$-nilpotent.
	\end{defn}
	
	\begin{lem}
		\label{lem:compactness_via_nilpotence}
		Let $E$ be a $G$-spectrum which is $\family$-nilpotent so that $\res_H^G E$ is compact for each $H \in G$. Then $E$ is compact. 
	\end{lem}
	
	\begin{proof}
		First, assume that $E$ admits an $\cA_\family$-module structure, so that the map $E \rightarrow E \otimes \cA_\family$ admits a retraction through the action map. Since retracts of compact objects are compact, it suffices to show that $E \otimes \cA_\family$ is compact.
		On underlying spectra, we compute
		\begin{equation*}
			E \otimes \cA_\family \simeq E \otimes \prod_{G/H \in \family} G/H_+^\vee \simeq E \otimes \bigoplus_{G/H \in \family} E \otimes  G/H_+ \simeq \bigoplus_{G/H \in \family} \ind_H^G \res_H^G E.
		\end{equation*}
		The second equivalence uses that $\spectra_G$ is semiadditive and that $G/H_+$ is selfdual, by the Wirthm\"uller isomorphism. The induction operation $\ind_H^G$ sends compact objects to compact objects, hence $E \otimes \cA_\family$ is compact.
		To proceed to the general case, consider the $\cA_\family$-Adams tower of $E$.
		\begin{equation*}
			\dots \rightarrow  E \otimes \cI^{\otimes 3} \rightarrow E \otimes \cI^{\otimes 2} \rightarrow E \otimes \cI\rightarrow E.
		\end{equation*}
		Note that $\res_H^G \cA_\family$ is compact in $\spectra^H$, so that also $\res_H^G \cI$ is compact. This implies that under the condition of the Lemma, every term in the $\cA_\family$-Adams tower of $E$ has the property that its restriction to $\spectra_H$ is compact. Nilpotence means that for some $n$ large enough, the map $E \otimes \cI^{\otimes n} \rightarrow E$ is null, so that $E$ is a retract of $\cofib(E \otimes \cI^{\otimes n} \rightarrow E )$. But this cofibre has a finite filtration by terms of the form
		\begin{equation*}
			\cofib( E \otimes \cI^{\otimes k+1} \rightarrow E \otimes \cI^{\otimes k}) \simeq E \otimes \cI^{\otimes k} \otimes \cA_\family
		\end{equation*}
		which admits an $\cA_\family$-module structure, has $\res_H^G E$ compact for $G/H \in \family$ and hence is compact.
	\end{proof}
	
	The next lemma is used in the second part of the article to ensure that a constructed $G$-spectrum is nilpotent with respect to a certain family. Recall that $\Loc{G}{G/H} \simeq \spectra_H$. The functors $(G/H)_!$ resp. $(G/H)_\ast$ are called \textit{induction} and \textit{coinduction} in the literature, and an essential fact in genuine equivariant homotopy theory is that they agree. 
	
	\begin{lem}
		\label{lem:induced_and_coinduced_nilpotent}
		Let $\family$ be a family, and assume that $G/H \in \family$. Then then the functor
		\begin{equation*}
			(G/H)_! \simeq (G/H)_\ast \colon  \spectra_H \rightarrow \spectra_G
		\end{equation*}
		takes values in $\family$-nilpotent $G$-spectra.
	\end{lem}
	
	\begin{proof}
		Recall that modules over $(G/H)_+^\vee \simeq (G/H)_\ast(\unit)$ are $\family$-nilpotent. But as $(G/H)^\ast$ is symmetric monoidal, its right adjoint $(G/H)_\ast$ is lax monoidal. Hence it refines to a functor to the category of $(G/H)_\ast(\unit)$-modules, in particular takes values in $\family$-nilpotent $G$-spectra.
	\end{proof}
	
	\begin{lem}
		\label{lem:nilpotence_for_cohomology_over_products}
		Let $\family$ be a family and $G/H \in \family$.
		Let $Y$ be any $G$-space and $X= G/H \times Y$. Then both $X_!$ and $X_\ast$ take values in $\family$-nilpotent $G$-spectra.
	\end{lem}
	
	\begin{proof}
		Let $q \colon X  = Y \times G/H \rightarrow G/H$ denote the projection. Then $X_! \simeq (G/H)_! q_!$ and $X_\ast \simeq (G/H)_\ast q_\ast$, so the claim follows from \cref{lem:induced_and_coinduced_nilpotent}.
	\end{proof}

	\subsection{Characterisation of $G$-Poincar\'e spaces}
	
	Let $G$ be a finite group. In this subsection, we study compact $G$-spaces $X$, so that for all $H \leq G$, $X^H$ is a Poincar\'e space, with the goal of producing criteria for $X$ being $G$-Poincar\'e. Note that for a $G$-spectrum $E \in \spectra_G$, the following are equivalent.
	\begin{enumerate}
		\item $E$ is invertible.
		\item $E$ is dualisable and for each $H \leq G$, $\Phi^H E$ is invertible.
		\item $E$ is compact and for each $H \leq G$, $\Phi^H E$ is invertible.
	\end{enumerate}
	To set up notations for the next lemma, if $X$ is a $G$-space, we write $\epsilon \colon X^G \rightarrow X$ for the inclusion of the fixed points. Note that we get an adjunction
	\begin{equation*}
		\epsilon_! \colon \Loc{G}{X^G} \rightleftharpoons \Loc{G}{X} \cocolon \epsilon^\ast.
	\end{equation*}

	\begin{lem}
		\label{lem:pd_in_terms_of_cpt_object_preservation}
		Let $X$ be a compact $G$-space. Assume that for each $H \leq G$, the subspace $X^H$ is a non-equivariant Poincar\'e duality space. Then the following are equivalent.
		\begin{enumerate}
			\item The space $X$ is a $G$-Poincar\'e duality space.
			\item The functor $X_\ast \colon \Loc{G}{X} \rightarrow \spectra_G$ preserves compact objects.
		\end{enumerate}
		If for each $H < G$, the $H$-space $\res_H^G X$ is $H$-Poincar\'e, then $(2)$ is equivalent to:
		\begin{enumerate}
			\setcounter{enumi}{2}
			\item The functor $X_\ast  \epsilon_! \colon \Loc{G}{X^G} \rightarrow \spectra_G$ preserves compact objects.
		\end{enumerate}
	\end{lem}

	\begin{proof}
		First we prove that $(1)$ implies $(2)$.
		If $X$ is a $G$-Poincar\'e space, then writing $X_\ast = X_! \circ (D_X \otimes -)$ writes $X_\ast$ as the composite of an equivalence and a functor which has a right adjoint which is itself a left adjoint, estabilishing that it preserves compact objects.
		
		To prove that $(2)$ implies $(1)$, note that invertibility can be checked pointwise in the following sense. For each $H \leq G$, and $x \in X^H$, we get an associated map $i_x \colon G/H \rightarrow X$. Write $D_X(x)$ for the image of $D_X$ under
		\begin{equation*}
			\Loc{G}{X} \xrightarrow{i_x^\ast} \Loc{G}{G/H} \simeq \spectra_H.
		\end{equation*}
		If $D_X(x)$ is invertible for all such $(H,x)$, then $D_X$ is invertible. Note that for $K \leq H$, we have $\Phi^K D_X(x) = D_{X^K}(x)$, which is invertible by the assumption that $X^K$ is nonequivariantly Poincar\'e. So it suffices to show that $D_X(x)$ is compact. By $(1)$, $X_\ast (i_x)_!(\unit) \simeq (G/H)_!(i_x^\ast D_X)$ is compact. In other words, $\ind_H^G D_X(x)$ is compact. But induction reflects compactness, so in fact $D_X(x)$ is compact, as desired.
		
		For the addendum, note that $(2)$ implies $(3)$. Assuming $(3)$, we note that $D_X(x)$ is invertible for each pair $(H < G,x \in X^H)$, since it identifies with $D_{\res_H^G X}(x)$. Hence it suffices to show that for $x \in X^G$, $D_X(x) \simeq X_\ast((i_x)_! \unit)$ is invertible. Factoring $i_x$ through $\epsilon$, we use the assumption to see that it is compact. As before, all geometric fixed points of $D_X(x)$ are invertible, so $D_X(x)$ is indeed invertible.
	\end{proof}

	\begin{lem}
		\label{lem:using_PD_for_subgroups}
		Suppose that for each $H \in \family$ the $H$-space $\res^G_H X$ is a $H$-Poincar\'e space. Then the functor $X_\ast(-) \otimes \cA_\family$ preserves compact objects.
	\end{lem}
	
	\begin{proof}
		It suffices to show that the functor $X_\ast(-) \otimes 	G/H_+$ preserves compact objects for $G/H\in \family$. Consider the projection $q \colon X \times G/H \rightarrow X$. Then we compute
		\begin{equation*}
			(X \times G/H)(q^\ast(-)) \simeq X_\ast q_\ast q^\ast(-) \simeq X_\ast(- \otimes X^\ast (G/H)_+^\vee) \simeq X_\ast(-) \otimes (G/H)_+^\vee \simeq X_\ast(-) \otimes G/H_+
		\end{equation*}
		using the right projection formula \cref{eq:right_projection} and the Wirthm\"uller isomorphism. Now $X \times G/H$ is $G$-Poincar\'e since $\res_H^G X$ is $H$-Poincar\'e. So it suffices to show that $q^\ast$ preserves compact objects. The Wirthm\"uller isomorphism implies that $q_\ast \simeq q_!$, hence $q^\ast$ has a right adjoint which is itself a left adjoint, and so preserves compact objects. 
	\end{proof}
	
	\begin{lem}
		\label{lem:automatic_nilpotence}
		Let $X$ be a compact $G$-space. Then, unconditionally, the cofibre of the map
		\begin{equation*}
			X_\ast \rightarrow X^G_\ast \epsilon^\ast
		\end{equation*}
		takes values in $\proper$-nilpotent $G$-spectra.
	\end{lem}
	
	\begin{proof}
		In $(\spc_G)_{X^{G}/}$, the $G$-space $X$ is a retract of a $G$-space $Y$ obtained by adding finitely many cells with isotropy in $\proper$. This lets us reduce to the case where $X$ itself has finitely many cells relative to $X^G$ with isotropy in $\proper$. Inductively, we reduce to the case of a single cell attachment as below.
		\begin{equation*}
			\begin{tikzcd}
				S^k \times G/H \ar[dr, phantom, "\lrcorner", very near end] \ar[d, "p"'] \ar[r, "q"] & U \ar[d, "P"]\\
				G/H \ar[r, "Q"'] & V
			\end{tikzcd}
			\hspace{5mm}
			\rightsquigarrow
			\hspace{5mm}
			\begin{tikzcd}
				V_\ast \ar[r] \ar[d] \ar[dr, phantom, "\ulcorner", very near start] \ar[d]  & (G/H)_\ast Q^\ast \ar[d] \\
				U_\ast P^\ast \ar[r] & (G/H \times S^k)_\ast (Qp)^\ast \simeq (G/H \times S^k)_\ast (Pq)^\ast
			\end{tikzcd}
		\end{equation*}
		Both source and target of the right hand vertical arrow in the right diagram above take values in $\family$-nilpotent $G$-spectra by \cref{lem:nilpotence_for_cohomology_over_products}. Since that square is cartesian, $\cofib(V_\ast \rightarrow U_\ast P^\ast)$ takes values in $\family$-nilpotent $G$-spectra as well.
	\end{proof}
	
	\begin{obs}
		Let $f \colon A \rightarrow B \in \spectra^G$ be a map. Assume that $\cofib(f)$ is $\family$-nilpotent for some family $\family$. Consider the category of diagrams
		\begin{equation*}
			A \rightarrow A' \rightarrow B
		\end{equation*}
		for which $\cofib(A \rightarrow A')$ is compact and $\family$-nilpotent. Then that category is filtered, with colimit $A \rightarrow B = B$.
	\end{obs}
	
	\begin{proof}[Proof of \cref{thm:characterisation_of_pd}]
		Let $\xi \in \Loc{G}{X^G}$ be compact. Since $X^G$ is Poincar\'e, also $X_\ast^G(\xi)$ is compect. Before proving either direction, we construct a useful factorisation of the map $X^G_\ast(\xi) \rightarrow X^G_\ast \epsilon^\ast \epsilon_!(\xi)$.
		
		Since $\cofib(X_\ast \epsilon_! (\xi) \rightarrow X_\ast^G \epsilon^\ast \epsilon_!(\xi))$ is $\proper$-nilpotent by \cref{lem:automatic_nilpotence}, we can find a filtered diagram $\family_i \in \spectra^G_{X_\ast \epsilon_! (\xi)/}$ with colimit $X_\ast^G \epsilon^\ast \epsilon_!(\xi)$, so that all maps
		$X_\ast \epsilon_! (\xi) \rightarrow \family_i$ have both compact and $\proper$-nilpotent cofibres. Since $X^G_\ast(\xi)$  is compact, there exists an $i$ and a factorisation as follows.
		\begin{equation*}
			\begin{tikzcd}
				& X_\ast \epsilon_! (\xi) \ar[d] \\
				& \family_i \ar[d, "l"] \\
				X^G_\ast(\xi) \ar[ur, dashed, "h"] \ar[r, "u"] & X_\ast^G \epsilon^\ast \epsilon_!(\xi)
			\end{tikzcd}
		\end{equation*}
		
		Since $\cofib(l)$ is $\proper$-nilpotent, $\cofib(h)$ is $\proper$-nilpotent if and only if $\cofib(u)$ is $\proper$-nilpotent. Both source and target of $\res_H^G(h)$ are compact for every $G/H \in \proper$, so by \cref{lem:compactness_via_nilpotence} this is equivalent to $\cofib(h)$ being compact. Hence it is equivalent to $\family_i$ being compact.  By construction of $\family_i$, this in turn is equivalent to $X_\ast \epsilon_!(\xi)$ being compact. In total, $\cofib(u)$ is $\proper$-nilpotent if and only if $X_\ast \epsilon_!(\xi)$ is compact.
		
		Referring to the formulation of \cref{thm:characterisation_of_pd}, 
		we have shown that $\cref{eq:cofibre}$ sends compact objects to $\proper$-nilpotent objects if and only if $X_\ast \epsilon_!$ sends compact objects to compact objects. By \cref{lem:pd_in_terms_of_cpt_object_preservation}, this is equivalent to $X$ being a $G$-Poincar\'e space.
	\end{proof}

	\section{Aspherical Borel Poincar\'e spaces, and genuine virtual Poincar\'e duality group.}
	
	In this section, we use the criterion from \cref{thm:characterisation_of_pd} to prove \cref{thm:borel_aspherical_pd}. It says that for a certain class of compact $G$-spaces $X$, equivariant Poincar\'e duality holds if and only if the fixed point spaces $X^{H}$ are nonequivariant Poincar\'e spaces.
	Before we prove the result, we give some context on the result. 
	In \cref{sec:borel_and_aspherical} we demonstrate that our result can really be viewed as a result about discrete groups.
	
	\subsection{Borel and aspherical $G$-spaces}
	
	\label{sec:borel_and_aspherical}
	
	Let $X$ be a Borel $G$-space so that $X^{e}$ is aspherical. For us, this means connected, with contractible universal cover, or equivalently, trivial higher homotopy groups. 
	
	We write $\Gamma\coloneqq \pi_1(X_{hG})$ for its orbifold fundamental group, and $\pi = \pi_1(X)$. They fit in a short exact sequence of discrete groups
	\begin{equation*}
		1 \rightarrow \pi \rightarrow \Gamma \rightarrow G \rightarrow 1.
	\end{equation*}
	\begin{rmk}
		\label{rmk:canonical_presentation}
		The $G$-space $X$ admits a description purely in terms of the short exact sequence above, namely
		\begin{equation}
			\label{eq:canonical_presentation}
			\pi \backslash E_\finite \Gamma \simeq X.
		\end{equation}
		Here, $E_\finite \Gamma$ is a universal $\Gamma$-space for the family of finite subgroups. Under the name \textit{classifying space for proper actions}, there is an extensive literature, and spaces of this kind are extremly relevant to the Farrell--Jones conjecture, or the Baum--Connes conjecture, see \cite{IC25} for a survey. In particular, we refer to \cite[Ch. 11]{IC25} for special cases in which $E_\finite \Gamma$ admits a particularly nice description. Another of the reasons it is of great interest, is that it is quite often finite as a $\Gamma$-space. For example, \cite{HP26} studies invariants of discrete groups (such as arithmetic groups, or mapping class groups of surfaces) by analysinig topological invariants of classifying spaces for proper actions.
		
		To see \cref{eq:canonical_presentation}, note that the map $X^{e}_{hG} \rightarrow BG$ can be identified with the map $B\Gamma \rightarrow BG$. Since $X$ is Borel, that implies that if $Y$ is any $G$-space, an equivalence $(Y^{e}_{hG} \rightarrow BG) \simeq (B\Gamma \rightarrow BG)$ induces a $G$-map $Y \rightarrow X$ which is an equivalence of underlying spaces. 
		
		Note that the quotient $\pi \backslash E_\finite \Gamma$ carries a residual $G$-action.
		Furthermore, as $\pi$ is torsionfree, the $\pi$-action on $E_\finite \Gamma$ is free and so
		\begin{equation*}
			(\pi \backslash E_\finite \Gamma)^{e}_{hG} \simeq ((E_\finite \Gamma)^{e}_{h\pi})_{hG} \simeq (\ast_{h\pi})_{hG} \simeq \ast_{h\Gamma} \simeq B\Gamma.
		\end{equation*}
		Hence, we get an induced map $\pi \backslash E_\finite \Gamma \rightarrow X$. In \cite[Thm. 1.3.]{kremer2025}, we proved that $(\pi \backslash E_\finite \Gamma)$ is a Borel $G$-space as well.
		This proves that this induced map is in fact an equivalence.
	\end{rmk}
	
	The goal of the rest of this section is to identify the fibre of the map $X^G \rightarrow X$ as a $G$-set with a unique fixed point, which is the result of in \cref{lem:G_set_with_unique_fp}. 
	
	\begin{lem}
		\label{lem:discrete_fibres}
		The map $X^{hG} \rightarrow X^{e}$ has discrete fibres.
	\end{lem}
	
	\begin{proof}
		Note that $X^G \simeq X^{hG}$ may be identified with the space of sections of the map $B\Gamma \simeq X^e_{hG} \rightarrow BG$. Motivated by this, we consider the spaces of fillers in in the diagrams below.
		\begin{equation*}
			\left\{ \begin{tikzcd}
				\ast \ar[d] \ar[r] & B\Gamma \ar[d] \\
				BG \ar[r, "="] \ar[ur, dashed] & BG
			\end{tikzcd} \right\}
			\rightarrow
			\left\{ \begin{tikzcd}
				 & B\Gamma \ar[d] \\
				BG \ar[r, "="] \ar[ur, dashed] & BG
			\end{tikzcd} \right\}
			\rightarrow
			\left\{ \begin{tikzcd}
				& B\Gamma \ar[d] \\
				\ast \ar[r] \ar[ur, dashed] & BG
			\end{tikzcd} \right\}
		\end{equation*}
		The last map identifies with the map $X^{hG} \rightarrow X^{e}$. The fibre is the space of pointed sections of the map $B\Gamma \rightarrow BG$. This space of maps is equivalent to the space of $E_1$-sections of the map of $E_1$-groups $\Gamma \rightarrow G$. Since $\Gamma$ and $G$ are both discrete, this space is a set.
	\end{proof}

	\begin{lem}
		\label{lem:borel_set_is_G_set}
		Let $T$ be a Borel $G$-space such that $T^{e}$ is a set. Then $T$ is a $G$-set.
	\end{lem}
	
	\begin{proof}
		Taking homotopy fixed points commutes with disjoint unions of $G$-spaces. We may therefore assume that $T^{e}$ is a transitive $G$-set. Hence it suffices to show that for each finite subgroups $K,H \subset G$ the map $(G/H)^K \rightarrow (G/H)^{hK}$ is an equivalence. Since this only depends on the underlying $K$-set of $G/H$, we may again decompose into orbits and reduce to the case $K=G$. If $H=G$, then both sides are contractible. If $H\neq G$, then we claim that $(G/H)^{hG} \simeq \emptyset$. Indeed, if it were non-empty, the map $BH \rightarrow BG$ would admit a section, which is impossible since in that case the map $H \rightarrow G$ would admit a section as well.
	\end{proof}
	
	\begin{lem}
		\label{lem:G_set_with_unique_fp}
		If $X$ is a Borel $G$-space with $X^{e}$ aspherical and $\pi= \pi_1(X^{e})$ torsionfree. Then for each $\ast \in X^G$, the fibre $T \coloneqq \ast \times_{X} X^{G}$ is a $G$-set with a unique fixed point.
	\end{lem}
	
	\begin{proof}
		By \cref{lem:discrete_fibres}, we know that $T^e$ is discrete. Also note that $T^{hG} \simeq \ast^{hG} \times_{X^{hG}} X^{hG} \simeq  \ast$. It is left to show that $T$ is a $G$-set. We verify that it is Borel and appeal to \cref{lem:borel_set_is_G_set}.
		
		Since Borel $G$-spaces are closed under limits, it suffices to show that $X^{G} \simeq X^{hG}$, with the trivial action, is Borel.
		This means that we have to show that evaluation at the basepoint induces an equivalence $\map(BG, X^{hG}) \rightarrow X^{hG}$, or equivalently that for each $\ast \in X^{hG}$ the space of pointed maps $\map_\ast(BG,X^{hG})$ is contractible.
		
		Since the fibre $T^{e}$ is discrete, it suffices to show that $\map_\ast(BG,X^{e})$ is contractible. Since $X^{e} \simeq B\pi$, this space is equivalent to the set of group homomorphisms  $G \rightarrow \pi$. By assumption, $G$ is finite and $\pi$ torsionfree, so this set contains a single element.
	\end{proof}
	
	\begin{rmk}
		We note that the content of \cref{lem:G_set_with_unique_fp} can be proved by a direct computation using the presentation in terms of $E_\finite \Gamma$. This route was taken in \cite{pd2} in the special case where $G$ is cyclic of prime order. We present the above more conceptual argument, although it is not really shorter, in the hope that some readers might find it useful to have both approaches in the literature.
	\end{rmk}
	
	\begin{rmk}
		\label{rmk:explicit_formulas_for_homotopy_fixed_points}
		Note that the proof of \cref{lem:discrete_fibres} gives a rather direct presentation of $X^{hG}$. To be precise, writting $\mathcal{F}\mathrm{ull}_G$ for the set of $F \subset \Gamma$ such that the composite $F \subset \Gamma \rightarrow G$ is an isomorphism, we have identified the fibre of $X^{hG} \rightarrow X^{e}$ with $\mathcal{F}\mathrm{ull}_G$. Now $X^{e} \simeq B\pi$, so $X^{hG}$ is the homotopy quotient of $\mathcal{F}\mathrm{ull}_G$ by a $\pi$-action. That $\pi$-action is by conjugation. Writing $N_\pi F$ for the elements of $\pi$ that normalise $F \subset \Gamma$, we see that
		\begin{equation*}
			X^{hG} \simeq \coprod_{[F] \in \mathcal{F}\mathrm{ull}_G/\pi} BN_\pi F.
		\end{equation*}
		More generally, we can compute $X^{hH}$ for an arbitrary subgroup $H \leq G$. Consider the set $\mathcal{F}\mathrm{ull}_H$ of $F \subset \Gamma$ so that the composite $F \subset \Gamma \rightarrow G$ is an isomorphism onto $H$. Then, repeating the above arguments the Borel $H$-space $\res_H^G X$, we get
		\begin{equation*}
			X^{hH} \simeq \coprod_{[F] \in \mathcal{F}\mathrm{ull}_H/\pi} BN_\pi F.
		\end{equation*}
		This formula is useful to check the criterion of \cref{thm:borel_aspherical_pd}: one simply has to check that for each finite subgroup $F \subset \Gamma$ of the orbifold fundamental group, the subgroup $N_\pi G \subset \pi$ is a Poincar\'e duality group.
	\end{rmk}
	
	\begin{rmk}
		We also mention that the literature contains constructions of compact Borel aspherical $C_2$-spaces $X$ for which $X^{e}$ is Poincar\'e, while $X^{C_2}$ is not. In \cite[Thm. 2.2.]{FL04}, the Farrell-Lafont construct a (word-hyperbolic) Poincar\'e duality group $\pi$ with a $C_2$-action, such that $\pi^{C_2}$ is not a Poincar\'e duality group. Then $B\pi$, with the induced $C_2$-action, is such an example, and $(B\pi)^{hC_2}$ contains $B(\pi^{C_2})$ as a component.
	\end{rmk}
	
	\subsection{Equivariant Poincar\'e duality for Borel aspherical $G$-spaces}
	
	In this final subsection, we prove \cref{thm:borel_aspherical_pd}. In the course of the proof, $X$ is a compact $G$-space with $X^{e}$ an aspherical space.
	
	\begin{proof}[Proof of \cref{thm:borel_aspherical_pd}]
		The direction $(1)$ implies $(2)$ is clear. For the direction $(2)$ implies $(1)$, by induction on the order of $G$, we can assume that $\res_H^G X$ is $H$-Poincar\'e for all $H < G$. Hence it suffices to verify the criterion of \cref{thm:characterisation_of_pd}, that 
		\begin{equation*}
			\cofib(X^G_\ast \rightarrow X^G_\ast \epsilon^\ast \epsilon_!)
		\end{equation*}
		sends compact objects to $\proper$-nilpotent $G$-spectra. It suffices to check this for local systems of the form $i_!(E)$, where $i \colon \ast \rightarrow X^G$ is a point, and $E \in \spectra_G$ is compact.
		
		We first compute $\epsilon^\ast \epsilon_! i_!(E)$.
		Consider the following pullback.
		\begin{equation*}
			\begin{tikzcd}
				T \ar[r, "p"] \ar[d, "q"] & X^G \ar[d, "\epsilon"] \\
				\ast \ar[r, "\epsilon i"] & X
			\end{tikzcd}
		\end{equation*}
		As shown in \cref{lem:G_set_with_unique_fp}, $T$ is a $G$-set with a unique fixed point. Hence, we have a canonical section $s$ of $q$, and $i = ps$.  We compute
		\begin{align*}
			\cofib(X^G_\ast i_!(E) \rightarrow X^G_\ast \epsilon^\ast \epsilon_! i_!(E)   ) & \simeq \cofib(X^G_\ast i_!(E) \rightarrow X^G_\ast p_! q^\ast(E)   )\\
			& \simeq \cofib(X^G_\ast p_! s_!(E) \rightarrow X^G_\ast p_! q^\ast(E)   )\\
			& \simeq X_\ast^G p_! \cofib (s_!E \rightarrow q^\ast E) .
		\end{align*}
		Write $T' = T \setminus \{s(\ast)\}$.
		The cofibre of the map $s_! \rightarrow q^\ast$ can be identified with $j_! (T')^\ast$, where $j \colon T' \subset T$ denotes the inclusion. Hence, we are left to show that $X_\ast^G p_! j_! (T')^\ast(E)$ is $\proper$-nilpotent. Since $T'$ is a $G$-set with isotropy in $\proper$, this is a consequence of \cref{lem:nilpotence_for_stuff_over_F_sets}.
	\end{proof}
	
	\begin{lem}
		\label{lem:nilpotence_for_stuff_over_F_sets}
		Let $T$  be a (possibly infinite)  $G$-set with isotropy in a family $\family$. Let $Y$ be a compact space, viewed as a $G$-space with the trivial action. Then, for each $\xi \in \Loc{G}{T}$, and any $G$-map $p \colon T \rightarrow Y$, the $G$-spectrum $Y_\ast p_!(T^\ast E)$ is $\proper$-nilpotent.
	\end{lem}
	
	\begin{proof}
		The result is stable under finite disjoint unions in the $G$-set $T$. Hence we can assume that $T$ is of the form $G/H \times R$, for some set $R$ with trivial $G$-action. We write
		\begin{align*}
			Y_\ast p_! T^\ast E  &\simeq Y_!(p_!(\xi) \otimes D_Y )\\
			& \simeq Y_! p_!(\xi \otimes p^\ast D_Y) \\
			& \simeq T_!(\xi \otimes p^\ast D_Y  ).
		\end{align*}
		But by \cref{lem:nilpotence_for_cohomology_over_products}, $T_! = (R \times G/H)_!$ takes values in $\family$-nilpotent $G$-spectra.
	\end{proof}

	\subsection*{Acknowldedgements and AI disclosure}
	We thank Dominik Kirstein and Kaif Hilman for useful conversations.
	The author was supported through the Danish National
	Research Foundation through the Copenhagen Center for Geometry and Topology (DNRF151).No generative AI was used in writing the article.
	
	\printbibliography
	
\end{document}